\documentclass[12pt,reqno]{article}
\usepackage{amssymb, amsthm, amsmath, amsfonts, stmaryrd, latexsym, txfonts, pxfonts, wasysym}
\usepackage{enumitem}
\usepackage{pdfsync}

\usepackage[usenames]{color}

\usepackage{fullpage}
\usepackage{setspace}
\usepackage[colorlinks=true,
linkcolor=webgreen,
filecolor=webbrown,
citecolor=webgreen]{hyperref}

\definecolor{webgreen}{rgb}{0,.5,0}
\definecolor{webbrown}{rgb}{.6,0,0}

\usepackage{color}
\usepackage{fullpage}
\usepackage{float}

\usepackage{graphicx,amsmath,amssymb}
\usepackage{amsthm}
\usepackage{amsfonts}
\usepackage{latexsym}
\usepackage{epsf}

\newtheorem{thm}{Theorem}[section]

\newtheorem{lem}[thm]{Lemma}

\theoremstyle{definition}
\newtheorem{defn}[thm]{Definition}

\newtheorem{con}[thm]{Construction}
\newtheorem{notn}[thm]{Notation}

\theoremstyle{remark}
\newtheorem{rem}[thm]{Remark}

\newcommand{\dm}{/\!/}

\renewcommand{\S}{{\mathcal S}_c}
\newcommand{\T}{{\mathcal T}_c}

\newcommand{\Sp}{{\text{Span}}}
\newcommand{\sgn}{\text{sgn}}
\begin{document}

\begin{center}
\vskip 1cm{\LARGE\bf

A class of metathin hypergroups that cannot be realized as association schemes}

\vskip 1cm
\Large
Christopher French \\
Department of Mathematics and Statistics \\
Grinnell College \\
Grinnell, IA 50112 \\

\end{center}
\vskip .2in

\begin{abstract}
  We exhibit a set of metathin hypergroups that do not arise as the
  underlying hypergroup of an association scheme.  These hypergroups have a
  thin residue corresponding to the underlying abelian group of a $3$-dimensional
  vector space over a field of characteristic not equal to $2$; the
  quotient by the thin residue corresponds to the same group.
\end{abstract}

\noindent {\bf Mathematics Subject Classification (2020).} 20N20, 05E30

\noindent {\bf Keywords:} association scheme, hypergroup, metathin

\section{Introduction}

Association schemes can be viewed as generalizations of groups.
In particular, one class of association schemes, those which are {\it
  thin}, corresponds exactly to the class of all groups.
At the same time, association schemes can be viewed as
combinatorial objects, generalizing structures like strongly regular or
distance regular graphs.

One can isolate the group-theoretic component from the combinatorial
component of an association scheme.  To explain this, let us first recall
the definition of an association scheme.  (More details can be found in
\cite{ZA}.)  An association scheme on a set $X$ is a partition $S$ of the
power set of $X\times X$, with the following properties.

\begin{enumerate}
\item The set $1_X:=\{(x,x):x\in X\}$ is in $S$.
\item For each $p\in S$, the set $p^*:=\{(y,x)|(x,y)\in p\}$ is in $S$.

\item For each $p,q,r\in S$, there is a cardinal number $a_{pq}^r$ such that
  whenever $(x,y)\in r$,
  \[|\{z\in X:(x,z)\in p, (z,y)\in q\}|=a_{pq}^r.\]

\end{enumerate}

The elements in $S$ are called the {\it relations} of the association
scheme, while the elements in $X$ are called the {\it points}.  We will
often refer to an association scheme as a {\it scheme} for short.

When given elements $p,q,r\in S$, we define $pq$ to be the set of all $r\in S$ such that
$a_{pq}^r>0$.  That is, $r$ belongs to the set $pq$ whenever there exist elements
$x,y,z\in X$ such that $(x,z)\in p$, $(z,y)\in q$, and $(x,y)\in r$.  When
$P$ and $Q$ are subsets of $S$, we can define $PQ$ to be the set
$\cup_{p\in P, q\in Q} pq$.  Thus, in particular, we have $pq=\{p\}\{q\}$.  We write $Pq$ and
$pQ$ for the sets $P\{q\}$ and $\{p\}Q$ respectively.

The following properties then hold for association schemes.

\begin{enumerate}
\item for any $p,q,r\in S$, $(pq)r=p(qr)$.
\item for any $p\in S$, $1_Xp=\{p\}=p1_X$.
\item for any $p,q,r\in S$, if $r\in pq$, then $p\in rq^*$ and $q\in p^*r$.
\end{enumerate}

The three properties above mirror the axioms that define a group.  Indeed,
one could define a group as a set $G$ with a distinguished
element $1$, together with a binary operation, and an {\it inversion function} $*:G\to G$,
having the following properties:

\begin{enumerate}
\item for any $p,q,r\in G$, $(pq)r=p(qr)$.
\item for any $p\in G$, $1p=p=p1$.
\item for any $p,q,r\in S$, if $r=pq$, then $p=rq^*$ and $q=p^*r$.
\end{enumerate}
It is not hard to check that this definition is equivalent to the standard
definition of a group.  Thus, with groups, we have a binary operation,
whereas we see a different kind of operation for the relations of a scheme.

When $p$ and $q$ are elements of a scheme $S$, note that $pq$ is a {\it set}, rather than
a single element.  This leads us to the consideration of hyperoperations.
A {\it hyperoperation} on a set $S$ is a
function from $S\times S$ to the power set of $S$.  For elements
$p,q\in S$, we write $pq$ for the image of $(p,q)$ under the
hyperoperation, and we call $pq$ the {\it hyperproduct} of $p$ and $q$.
When $P,Q$ are subset of $S$, we write $PQ$ for $\cup_{p\in P, q\in Q}pq$,
and when $p,q$ are elements in $S$, we write $Pq$ or $pQ$ for $P\{q\}$ and
$\{p\}Q$ respectively.  Now, following Zieschang \cite{ZH}, a {\it
  hypergroup}\footnote{Others have used the term hypergroup for a more
  general structure.  The structure being considered here is sometimes
  referred to in the literature as a polygroup.} is a set $S$, with a
distinguished element $1$, an inversion function $*:S\to S$, and a hyperoperation on
$S$ satisfying the same three properties below:

\begin{enumerate}
\item for any $p,q,r\in S$, $(pq)r=p(qr)$.
\item for any $p\in S$, $1p=\{p\}=p1$.
\item for any $p,q,r\in S$, if $r\in pq$, then $p\in rq^*$ and $q\in p^*r$.
\end{enumerate}

The element $1$ of a hypergroup will be referred to as its {\it neutral}
element.

We will say that a hypergroup ${\mathcal S}$ can be {\it realized as an association scheme}
if there exists a scheme $S$ on a set $X$ such that the underlying hypergroup of $S$
is isomorphic to ${\mathcal S}$.
Given a particular hypergroup (or a particular class of hypergroups), it is natural to ask
whether or not that hypergroup (or every
hypergroup in the class) can be {\it realized} as an association scheme.
The goal of
this paper is to answer this question for the class of {\it metathin}
hypergroups.  We now turn to a description of this class.

\subsection{Metathin association schemes and metathin hypergroups}

A metathin association scheme, loosely speaking, is an association scheme
which has a subscheme that corresponds to a group, with the corresponding
quotient scheme also corresponding to a group.  To make this more precise,
we first need to review the notion of subschemes and quotient schemes.

Suppose $S$ is a scheme on a set $X$.  A nonempty subset $T$ of $S$ is said
to be {\it closed} if, for any $p,q\in T$, the set $pq^*$ is a subset of
$T$.  It is easily seen that any intersection of closed subsets is closed.
If $R$ is any subset of $S$, then we write $\langle R\rangle$
for the intersection of all closed subsets of $S$ containing $R$.

When $x$ is an element in $X$ and $R$ is a subset of $S$, we write $xR$
for the set of all $y\in X$ such that $(x,y)\in r$ for some $r\in R$.  (For a single element $r\in S$,
we write $xr$ for $x\{r\}$.)
Now let $T$ be a closed subset.  Then, we refer to the subset $xT$ of $X$ as the {\it
  geometric coset} of $T$ containing $x$.  The set of all geometric
cosets forms a partition of $X$ (\cite[Lemma 2.1.4]{ZA}).  For each $t\in T$, we define $t_{xT}$ to
be $t\cap (xT\times xT)$.  Then one can show (\cite[Theorem 2.1.8]{ZA}) that the collection of subsets
$t_{xT}$, with $t\in T$, is a scheme on the set $xT$, and we call this
scheme the {\it subscheme} of $S$ defined by $xT$.

Now, we write $X/T$ for the set of geometric cosets.  For each $s\in S$, we define a
subset $s^T$ of $X/T\times X/T$ as follows:
\[s^T=\{(xT,yT):y\in xs\}.\]
Now, the sets $s^T$ form an association scheme on $X/T$ (see \cite[Theorem 4.1.3]{ZA}).
We denote this scheme $S\dm T$, and we call it the {\it quotient} scheme of $S$
with respect to the closed subset $T$.  One can show that for $p^T,q^T\in S\dm T$,
we have $p^Tq^T=\{r^T:r\in pTq\}$.

An element $s$ of a scheme $S$ is said to be {\it thin} if $s^*s=\{1_X\}$.
The set of all thin elements of a scheme $S$ is called the {\it thin
  radical} of $S$, and is denoted $O_{\vartheta}(S)$.  If
$S=O_{\vartheta}(S)$, then $S$ itself is said to be thin.  Whenever $X$ is
a finite set, the thin radical of $S$ is a closed subset of $S$ (see \cite[Lemma 2.5.9]{ZA}).

Now let $R$ be the union of all subsets $s^*s$ for $s\in S$.  Then the
closed subset $\langle R\rangle$ is called the {\it thin residue} of $S$,
denoted $O^{\vartheta}(S)$.  It can be shown that $S\dm O^{\vartheta}(S)$
is thin (\cite[Theorem 3.2.1, Lemma 4.2.5]{ZA}).  (Indeed, if $T$ is any closed subset of $S$ such that $S\dm T$ is
thin, then $T$ must contain $O^{\vartheta}(S)$ \cite[Lemma 4.2.7]{ZA}.)

\begin{defn}\label{def:metathinscheme} An association scheme $S$ on a set
  $X$ is a metathin scheme if $O^{\vartheta}(S)$ is contained in
  $O_{\vartheta}(S)$.
\end{defn}

The above definitions extend easily to hypergroups.  To see how, suppose
that $S$ is a hypergroup.  Then a nonempty subset $T$ of $S$ is said to be
{\it closed} if for any elements $p,q\in T$, we have $pq^*\subseteq T$.
It is easy to see that the intersection of closed subsets of a hypergroup is
closed.  So, when $R$ is a subset of $S$, we can define a closed subset
$\langle R\rangle$ as the intersection of all closed subsets of $S$
containing $R$.  When $T$ is a closed subset of $S$, one obtains a quotient hypergroup
$S\dm T$, where $p^Tq^T$ is defined to be $\{r^T:r\in pTq\}$ for
$p^T,q^T\in S\dm T$.

For $s\in S$, we say that $s$ is thin if $s^*s=\{1\}$.  Then the {\it
  thin radical} of $S$, denoted $O_{\vartheta}(S)$, is the subset of all
thin elements in $S$.  Assuming $O_{\vartheta}(S)$ is finite, it is also
closed \cite[Lemma 2.6.2]{ZH}.  Then we define the {\it thin residue} of $S$, denoted
$O^{\vartheta}(S)$, to be $\langle R\rangle$, where $R$ is the union of all
subsets $s^*s$, for $s\in S$.  The hypergroup $S\dm O^{\vartheta}(S)$
is then thin; in fact, if $S\dm T$ is thin for some closed subset $T$ of $S$, then
$O^{\vartheta}(S)\subseteq T$; cf. \cite[Theorem 4.4.1]{ZH}.

\begin{defn}\label{def:metathinhg} A hypergroup $S$ is a metathin
  hypergroup if $O^{\vartheta}(S)$ is contained in $O_{\vartheta}(S)$.
\end{defn}

Metathin schemes and hypergroups can each be viewed as extensions of groups
by groups.  Since extensions in group theory are classified by a
cohomological approach, using cocycles, it is natural to try to generalize
these techniques to metathin schemes and hypergroups.  Bang and Hirasaka do
exactly this for metathin association schemes (see \cite{BH}).  More
recently, in \cite{BWX}, Blau, Wroblewski, and Xu give a cohomological
approach to classifying metathin table algebras, a structure that sits
between association schemes and hypergroups\footnote{In fact, it follows
  from work in \cite{FZ} that metathin hypergroups determine metathin table
  algebras.}.  They in fact give necessary and sufficient conditions for a
cocycle that determines a metathin table algebra to determine a metathin
association scheme.  This paper builds on their work by providing examples
of metathin hypergroups that cannot be realized as metathin association
schemes.  However, in order to keep this paper self-contained, we avoid
making explicit use of their conditions.

Our paper is organized as follows.  In Section \ref{sec:HFC}, we describe a
construction for a class of metathin hypergroups that makes use of a
cocycle.  In Section \ref{sec:rea}, we present a necessary condition on
this cocycle for a hypergroup arising from this cocycle to be realized
as an association scheme.  Finally, in Section \ref{sec:exa}, we construct
an example of a cocycle that does not satisfy the condition from Section
\ref{sec:rea}, and thus determines a metathin hypergroup that cannot be
realized as an association scheme.

It is a pleasure to acknowledge that while the final results and proofs are
expressed without reference to external computational tools, much of the
initial search for the examples presented in this paper was done making use
of SageMath.

\section{Hypergroups from cocycles}\label{sec:HFC}

Let $F$ be a field, and let $V$ be a vector space
over $F$.  For a sequence $u_1,u_2,\ldots,u_k$ of vectors
in $V$, let $\Sp(u_1, u_2, \ldots, u_k)$ denote the span of the set
$\{u_1, u_2, \ldots, u_k\}$.

\begin{defn}\label{def:coc} A {\it cocycle} is a function
  \[c:V\times V\to V\]
  such that

  \begin{itemize}
  \item $c(0,0)=0$
  \item for any $u,v,w\in V$, we have
    \[c(v,w)-c(u+v,w)+c(u,v+w)-c(u,v)\in \Sp(u,v,w)\]
  \end{itemize}

\end{defn}

In this section, we will construct a hypergroup $\S$ from the vectors space
$V$ and the cocycle $c$.

\begin{lem}\label{lem:coc0}
  Let $c:V\times V\to V$ be a cocycle.  Then for any $v\in V$, we have
  \begin{enumerate}[label=(\roman*)]
  \item $c(v,0)\in \Sp(v)$
  \item $c(0,v)\in \Sp(v)$
  \end{enumerate}
\end{lem}

  \begin{proof}
    Applying the second condition of Definition \ref{def:coc} to $v,0,0\in V$ yields
    \[c(0,0)-c(v,0)+c(v,0)-c(v,0)\in \Sp(v,0,0).\]
    From the first condition of Definition \ref{def:coc}, $c(0,0)=0$.  We therefore get
    $-c(v,0)\in \Sp(v)$, which implies $c(v,0)\in \Sp(v)$.

    Applying the second condition of Definition \ref{def:coc} to $0,0,v\in V$ yields
    \[c(0,v)-c(0,v)+c(0,v)-c(0,0)\in \Sp(0,0,v).\]
    As above, we get $c(0,v)\in \Sp(v).$
  \end{proof}
  
\begin{defn}\label{def:equiv} For $(u,v)$ and $(u',v')$ in $V\times V$, we say $(u,v)\sim (u',v')$
  if $u=u'$ and $v'\in v+\Sp(u)$.
\end{defn}

It is easy to see that $\sim$ is am equivalence relation.

\begin{notn} For $(u,v)\in V\times V$, let $[u,v]$ be the equivalence class of $(u,v)$.
  Let $\S$ denote the set of such equivalence classes.
\end{notn}

For a cocycle $c$, we now define a hyperoperation $\cdot_c$ on $\S$.

\begin{defn}\label{def:hyperop}
  Let $c:V\times V\to V$ be a cocycle.  For $[u_1,v_1]$ and $[u_2,v_2]$ in
  $\S$, let \[[u_1,v_1]\cdot_c[u_2,v_2]=\{[u_1+u_2,v]|v\in v_1+v_2+c(u_1,u_2)+\Sp(u_1,u_2)\}\]
\end{defn}

\begin{lem}\label{lem:hyperop}
  For any cocycle $c$, the hyperoperation $\cdot_c$ is well-defined.
\end{lem}

\begin{proof}
  Suppose $(u_1,v_1)\sim (u_1',v_1')$ and $(u_2,v_2)\sim (u_2',v_2')$.
  First, since $u_1=u_1'$ and $u_2=u_2'$, we have $u_1+u_2=u_1'+u_2'$.
  Moreover, $c(u_1',u_2')=c(u_1,u_2)$.
  Also $v_1'\in v_1+\Sp(u_1)$ and $v_2'\in v_2+\Sp(u_2)$.
  Since $\Sp(u_1)$ and $\Sp(u_2)$ are each subsets of $\Sp(u_1,u_2)$,
  \[v_1'+v_2'\in v_1+v_2+\Sp(u_1,u_2).\]
  It follows that
  \[v_1'+v_2'+c(u_1',u_2')+\Sp(u_1',u_2')=v_1+v_2+c(u_1,u_2)+\Sp(u_1,u_2).\]
  Thus,
  \[[u_1',v_1']\cdot_c[u_2',v_2']=[u_1,v_1]\cdot_c[u_2,v_2].\]
\end{proof}

We now turn to showing that $(\S,\cdot_c)$ is a hypergroup.

\begin{lem}\label{lem:neutral}
  The element $[0,0]$ is a neutral element for the hyperoperation $\cdot_c$.
\end{lem}

\begin{proof}
  Let $[u_1,v_1]\in \S$ be arbitrary.  Then
\[[u_1,v_1]\cdot_c[0,0]=\{[u_1+0,v]|v\in v_1+c(u_1,0)+\Sp(u_1,0)\}.\]
By Lemma \ref{lem:coc0}, $c(u_1,0)\in \Sp(u_1)$, so we get
\[[u_1,v_1]\cdot_c[0,0]=\{[u_1,v]|v\in v_1+\Sp(u_1)\}.\]
From the definition of the equivalence relation $\sim$, if $v\in v_1+\Sp(u_1)$,
then $[u_1,v]=[u_1,v_1]$, so 
\[[u_1,v_1]\cdot_c[0,0]=\{[u_1,v_1]\}\]

A similar argument works to show that $[0,0]\cdot_c[u_1,v_1]=\{[u_1,v_1]\}$.
\end{proof}

We now define an inversion operation.

\begin{defn}\label{def:inverse} Let $*:\S\to \S$ be given by
  \[[u,v]^*=[-u,-v-c(-u,u)].\]
\end{defn}

\begin{lem} The operation $*$ is well-defined.
\end{lem}

\begin{proof}
  Suppose $(u',v')\sim (u,v)$.  Then $u'=u$ and $v'\in v+\Sp(u)$.  Thus, $-u'=-u$ and
  \begin{align*}
    -v'-c(-u',u')&=-v'-c(-u,u)\\&\in -v-c(-u,u)+\Sp(u)\\&=-v-c(-u,u)+\Sp(-u).
    \end{align*}
  Therefore, $[-u',-v'-c(-u',u')]=[-u,-v-c(-u,u)].$
\end{proof}

\begin{lem}\label{lem:inverse} The function $*:\S\to \S$ is an inversion function for the operation $\cdot_c$.
\end{lem}

\begin{proof}
  Suppose that $[u_3,v_3]\in [u_1,v_1]\cdot_c[u_2,v_2]$.  Then $u_3=u_1+u_2$ and \[v_3\in v_1+v_2+c(u_1,u_2)+\Sp(u_1,u_2).\]
  Since $u_3=u_1+u_2$, we have $u_1=u_3-u_2$, so $u_3\in \Sp(u_1,u_2)$ and $u_1\in \Sp(u_2,u_3)$.
  Thus
  \[\Sp(u_2,u_3)\subseteq \Sp(u_1,u_2)\subseteq \Sp(u_2,u_3),\]
  which implies $\Sp(u_2,u_3)=\Sp(u_1,u_2)$.

  By a similar argument, $\Sp(u_1,u_3)=\Sp(u_1,u_2)$.  For the remainder of the proof, we
  will write $U$ for this span.
  
  Now, since $u_1=u_3-u_2$ and $v_3\in v_1+v_2+c(u_1,u_2)+U$, we have $v_1\in v_3-v_2-c(u_1,u_2)+U$.
  From Definition \ref{def:coc}, applied to $u_3,-u_2,u_2$, we have
  \begin{align*}
    c(-u_2,u_2)-c(u_3-u_2,u_2)+c(u_3,0)-c(u_3,-u_2)&\in \Sp(u_3,-u_2,u_2)\\&=\Sp(u_2,u_3)=U.\end{align*}
  
  By Lemma \ref{lem:coc0}, $c(u_3,0)\in \Sp(u_3)\subseteq U$, and also $u_3-u_2=u_1$, so we get
  \[-c(u_1,u_2)+U=-c(-u_2,u_2)+c(u_3,-u_2)+U.\] Thus,
  $v_1\in v_3-v_2-c(-u_2,u_2)+c(u_3,-u_2)+U$.
  It follows that \[[u_1,v_1]\in [u_3,v_3]\cdot_c[-u_2,-v_2-c(-u_2,u_2)]=[u_3,v_3]\cdot_c[u_2,v_2]^*.\]

  Now, we also have $u_2=u_3-u_1$, and since $v_3\in v_1+v_2+c(u_1,u_2)+U$,
  we have $v_2\in v_3-v_1-c(u_1,u_2)+U$.
  From Definition \ref{def:coc}, applied to $-u_1,u_1,u_2$, we have
  \begin{align*}
  c(u_1,u_2)-c(0,u_2)+c(-u_1,u_1+u_2)-c(-u_1,u_1)&\in \Sp(-u_1,u_1,u_2)\\&=\Sp(u_1,u_2)=U.\end{align*}
  By Lemma \ref{lem:coc0}, $c(0,u_2)\in \Sp(u_2)\subseteq U$, and also $u_1+u_2=u_3$, so we get
  \[-c(u_1,u_2)+U=-c(-u_1,u_1)+c(-u_1,u_3)+U.\] Thus,
  $v_2\in v_3-v_1-c(-u_1,u_1)+c(-u_1,u_3)+U$.
  It follows that \[[u_2,v_2]\in [-u_1,-v_1-c(-u_1,u_1)]\cdot_c[u_3,v_3]=[u_1,v_1]^*\cdot_c[u_3,v_3].\]
\end{proof}

\begin{lem}\label{lem:assoc} The hyperoperation $\cdot_c$ on $\S$ is associative.
\end{lem}

\begin{proof}
  Let $[u_1,v_1], [u_2,v_2], [u_3,v_3]\in \S$ be arbitrary.  We must show
  \[([u_1,v_1]\cdot_c[u_2,v_2])\cdot_c[u_3,v_3]=[u_1,v_1]\cdot_c([u_2,v_2]\cdot_c[u_3,v_3]).\]

  Let $[u,v]\in ([u_1,v_1]\cdot_c[u_2,v_2])\cdot_c[u_3,v_3]$ be arbitrary.

  Then there exists $[u_{12},v_{12}]\in [u_1,v_1]\cdot_c[u_2,v_2]$ such that
  \[[u,v]\in [u_{12},v_{12}]\cdot_c[u_3,v_3].\]
  Since $[u_{12},v_{12}]\in [u_1,v_1]\cdot_c[u_2,v_2]$, it follows that $u_{12}=u_1+u_2$ and
  \[v_{12}\in v_1+v_2+c(u_1,u_2)+\Sp(u_1,u_2).\]
  Since $[u,v]\in [u_{12},v_{12}]\cdot_c[u_3,v_3],$ it follows that $u=u_{12}+u_3$ and
  \[v\in v_{12}+v_3+c(u_{12},u_3)+\Sp(u_{12},u_3).\]

  Combining the above equations, we obtain
  \[v\in v_1+v_2+c(u_1,u_2)+v_3+c(u_1+u_2,u_3)+\Sp(u_1,u_2,u_3).\]
  From Definition \ref{def:coc}, we have
  \[c(u_1,u_2)+c(u_1+u_2,u_3)\in c(u_2,u_3)+c(u_1,u_2+u_3)+\Sp(u_1,u_2,u_3),\]
  so
  \[v\in v_1+v_2+v_3+c(u_2,u_3)+c(u_1,u_2+u_3)+\Sp(u_1,u_2,u_3).\]
  That is, there exists $a_1,a_2,a_3\in F$ such that
  \[v=v_1+v_2+v_3+c(u_2,u_3)+c(u_1,u_2+u_3)+a_1u_1+a_2u_2+a_3u_3.\] Let
  $u_{23}=u_2+u_3$.  Also, let
  \begin{align*}
    v_{23}&=v_2+v_3+c(u_2,u_3)+a_2u_2+a_3u_3\\
          &\in v_2+v_3+c(u_2,u_3)+\Sp(u_2,u_3).
  \end{align*}

  Then \begin{align*}
    v&=v_1+v_{23}+c(u_1,u_2+u_3)+a_1u_1\\
     &\in v_1+v_{23}+c(u_1,u_{23})+\Sp(u_1,u_2+u_3).
                                        \end{align*}
  Therefore
  \[[u_{23},v_{23}]\in [u_2,v_2]\cdot_c[u_3,v_3],\]
  and
  \[[u,v]\in [u_1,v_1]\cdot_c[u_{23},v_{23}].\]
  We have thus shown
  \[([u_1,v_1]\cdot_c[u_2,v_2])\cdot_c[u_3,v_3]\subseteq [u_1,v_1]\cdot_c([u_2,v_2]\cdot_c[u_3,v_3]).\]

  The reverse containment is quite similar.  Here, we let
  \[[u,v]\in [u_1,v_1]\cdot_c([u_2,v_2]\cdot_c[u_3,v_3])\] be arbitrary.
    
  Then there exists $[u_{23},v_{23}]\in [u_2,v_2]\cdot_c[u_3,v_3]$ such that
  \[[u,v]\in [u_1,v_1]\cdot_c[u_{23},v_{23}].\]
  Since $[u_{23},v_{23}]\in [u_2,v_2]\cdot_c[u_3,v_3]$, it follows that $u_{23}=u_2+u_3$ and
\[v_{23}\in v_2+v_3+c(u_2,u_3)+\Sp(u_2,u_3).\]
Since $[u,v]\in [u_1,v_1]\cdot_c[u_{23},v_{23}],$ it follows that $u=u_1+u_{23}$ and
\[v\in v_1+v_{23}+c(u_1,u_{23})+\Sp(u_1,u_{23}).\]

Combining the above equations, we obtain
\[v\in v_1+v_2+v_3+c(u_2,u_3)+c(u_1,u_2+u_3)+\Sp(u_1,u_2,u_3).\]
From Definition \ref{def:coc}, we have
\[c(u_2,u_3)+c(u_1,u_2+u_3)\in c(u_1,u_2)+c(u_1+u_2,u_3)+\Sp(u_1,u_2,u_3),\]
so
\[v\in v_1+v_2+v_3+c(u_1,u_2)+c(u_1+u_2,u_3)+\Sp(u_1,u_2,u_3).\]
That is, there exist $a_1, a_2, a_3\in F$ such that
\[v=v_1+v_2+v_3+c(u_1,u_2)+c(u_1+u_2,u_3)+a_1u_1+a_2u_2+a_3u_3.\]  Let
$u_{12}=u_1+u_2$.  Also, let
\begin{align*}
  v_{12}&=v_1+v_2+c(u_1,u_2)+a_1u_1+a_2u_2\\
        &\in v_1+v_2+c(u_1,u_2)+\Sp(u_1,u_2).
\end{align*}

Then \begin{align*}
  v&=v_{12}+v_3+c(u_1+u_2,u_3)+a_3u_3\\
   &\in v_{12}+v_3+c(u_{12},u_3)+\Sp(u_1+u_2,u_3).
\end{align*}
Therefore,
\[[u_{12},v_{12}]\in [u_1,v_1]\cdot_c[u_2,v_2],\]
and
\[[u,v]\in [u_{12},v_{12}]\cdot_c[u_3,v_3].\]
We have thus shown
\[[u_1,v_1]\cdot_c([u_2,v_2]\cdot_c[u_3,v_3])\subseteq ([u_1,v_1]\cdot_c[u_2,v_2])\cdot_c[u_3,v_3].\]
Therefore, by double-containment,
\[[u_1,v_1]\cdot_c([u_2,v_2]\cdot_c[u_3,v_3])=([u_1,v_1]\cdot_c[u_2,v_2])\cdot_c[u_3,v_3].\]
\end{proof}

From Lemma \ref{lem:neutral}, \ref{lem:inverse}, and \ref{lem:assoc}, it
follows that $\S$ is a hypergroup.  We now turn to proving that $\S$ is a
metathin hypergroup.

\begin{lem}\label{lem:trp} Let $u,v,v'\in V$.  Then
  the following hold:

  \begin{enumerate}[label=(\roman*)]

  \item $[0,v]^*=[0,-v]$;
    
  \item $[0,v]^*\cdot_c [0,v]=\{[0,0]\}$;

  \item $[u,0]^*\cdot_c[u,0]=\{[0,w]|w\in \Sp(u)\}$;

  \item $[u,v]\cdot_c [0,v']=\{[u,v+v']\}=[0,v']\cdot_c[u,v]$.

    \end{enumerate}

  \end{lem}

  \begin{proof}

    For the first statement, recall from Definition \ref{def:coc} that $c(0,0)=0$, so
    by Definition \ref{def:inverse} we have
    $[0,v]^*=[0,-v]$.
    
    For the second statement, it follows from the first statement that
    \[[0,v]^*\cdot_c[0,v]=[0,-v]\cdot_c [0,v].\] Since $c(0,0)=0$, we have
    $-v+v+c(0,0)+\Sp(0)=\{0\}$, so it follows from Definition
    \ref{def:hyperop} that \[[0,-v]\cdot_c [0,v]=\{[0,0]\}.\]

    For the third statement, from Definition \ref{def:inverse}, we have
    \[[u,0]^*\cdot_c [u,0]=[-u,-c(-u,u)]\cdot_c[u,0].\] Since
    $-c(-u,u)+c(-u,u)=0$ and $\Sp(-u,u)=\Sp(u)$, it follows from Definition
    \ref{def:hyperop} that
    \[[u,0]^*\cdot_c [u,0]=\{[0,w]|w\in \Sp(u)\}.\]

    For the last statement, recall from Lemma \ref{lem:coc0} that $c(u,0)$
    and $c(0,u)$ each belong to $\Sp(u)$.  Therefore, from Definition
    \ref{def:hyperop}, we have
    \[[u,v]\cdot_c [0,v']=\{[u,v+v'+w]|w\in \Sp(u)\}\]
    and
    \[[0,v']\cdot_c [u,v]=\{[u,v'+v+w]|w\in \Sp(u)\}.\]
    From Definition \ref{def:equiv}, we have $[u,v+v'+w]=[u,v+v']$ for any
    $w\in \Sp(u)$, from which the last statement follows.
  \end{proof}

Let $\T$ denote the set of all elements in $\S$ of the form $[0,v]$ for some $v\in V$.
              
\begin{lem}\label{lem:tra} The thin radical of $\S$ coincides with $\T$.
\end{lem}

\begin{proof}
  Recall from Lemma \ref{lem:neutral} that $[0,0]$ is the neutral element of $\S$.
  Now, let $v\in V$ be arbitrary.  By Lemma \ref{lem:trp}(ii), $[0,v]$ is thin.

  Now, suppose $[u,v]$ is thin.  We have just seen that $[0,-v]$ is thin, and
  by Lemma \ref{lem:trp}(iv), we have
  \[[u,v]\cdot_c [0,-v]=\{[u,0]\}.\]
  Since the product of two thin elements is thin, we have $[u,0]$ is thin,
  so $[u,0]^*\cdot_c [u,0]=\{[0,0]\}$.
  But by Lemma \ref{lem:trp}(iii), $[u,0]^*\cdot_c[u,0]$ contains $[0,u]$.
  It follows that $[0,u]=[0,0]$, which implies $u=0$ since $\Sp(0)=\{0\}$.
  Thus, the only thin elements are those elements in $\T$.
\end{proof}

\begin{lem}\label{lem:tre}
  The thin residue of $\S$ coincides with $\T$.
\end{lem}

\begin{proof}
  Let $[0,u]\in \T$ be arbitrary.  By Lemma \ref{lem:trp}(iii),
  $[u,0]^*\cdot_c [u,0]$ contains $[0,u]$, so $\T$ is contained in the thin residue.

  Now consider any element $[u,v]\in \S$.  By Lemma \ref{lem:trp}(iv),
  we have $[u,v]\in [0,v]\cdot_c[u,0]$.  By Lemma \ref{lem:tra},
  $[0,v]$ is thin, so
  \begin{align*}
    [u,v]^*\cdot_c[u,v]&=[u,0]^*\cdot_c[0,v]^*\cdot_c[0,v]\cdot_c[u,0]\\
    &=[u,0]^*\cdot_c[u,0]
  \end{align*}

  By Lemma \ref{lem:trp}(iii), $[u,0]^*\cdot_c[u,0]\subseteq \T$.  Therefore,
  the thin residue is contained in $\T$.
\end{proof}

\begin{thm}\label{thm:mthg} The set $\S$ is a metathin hypergroup under the
  operation $\cdot_c$.
\end{thm}

\begin{proof} Lemmas \ref{lem:neutral}, \ref{lem:inverse}, and
\ref{lem:assoc} together imply that $\S$ is a hypergroup under $\cdot_c$.
Lemmas \ref{lem:tra} and \ref{lem:tre} together show that the thin residue
of $\S$ is thin.
\end{proof}

We will need the following lemma in the next section.

\begin{lem}\label{lem:realizablep}
  Let $u_1, u_2\in V$.  Then
  \begin{enumerate}[label=(\roman*)]

  \item $[u_1,0]^*\cdot_c[u_1+u_2,0]=\{[u_2,w]|w\in -c(u_1,u_2)+\Sp(u_1)\}$

  \item $[u_1+u_2,0]^*\cdot_c ([u_1,0]\cdot_c [u_2,0])
      =\{[0,c(u_1+u_2)+w]|w\in
      \Sp(u_1,u_2)\}$

  \item $[u_1,0]\cdot_c[u_2,0]\subseteq [u_1+u_2,0]\T$
    
    \end{enumerate}
    
\end{lem}

\begin{proof}
  For the first statement, from
  Definitions \ref{def:inverse} and \ref{def:hyperop} we have
  \begin{align*}
    [u_1,0]^*&\cdot_c[u_1+u_2,0]=[-u_1,-c(-u_1,u_1)]\cdot_c[u_1+u_2,0]\\
             &=\{[u_2,-c(-u_1,u_1)+c(-u_1,u_1+u_2)+v]|v\in \Sp(-u_1,u_1+u_2)\}\\
               &=\{[u_2,w]|w\in -c(-u_1,u_1)+c(-u_1,u_1+u_2)+\Sp(u_1,u_2)\}.
  \end{align*}
  By Definition \ref{def:coc} applied to $-u_1, u_1, u_2$, we have
  \begin{align*}
    c(u_1,u_2)-c(0,u_2)+c(-u_1,u_1+u_2)-c(-u_1,u_1)&\in \Sp(-u_1,u_1,u_2)\\
    &=\Sp(u_1,u_2).\end{align*}
  By Lemma \ref{lem:coc0}, $c(0,u_2)\in \Sp(u_2)$, so
  \[-c(-u_1,u_1)+c(-u_1,u_1+u_2)+\Sp(u_1,u_2)=-c(u_1,u_2)+\Sp(u_1,u_2).\]
  Thus,
  \[[u_1,0]^*\cdot_c[u_1+u_2,0]=\{[u_2,w]|w\in -c(u_1,u_2)+\Sp(u_1,u_2)\}\]
  From Definition \ref{def:equiv}, $[u_2,w]$ is unchanged when we add a
  multiple of $u_2$ to $w$, so
  \[[u_1,0]^*\cdot_c[u_1+u_2,0]=\{[u_2,w]|w\in -c(u_1,u_2)+\Sp(u_1)\}.\]

  For the second statement, from Definition \ref{def:hyperop}, we have
  \[[u_1,0]\cdot_c[u_2,0]=\{[u_1+u_2,v]|v\in c(u_1,u_2)+\Sp(u_1,u_2)\}.\]
  Fix $v\in c(u_1,u_2)+\Sp(u_1,u_2)$.  Then by Lemma \ref{lem:trp}(iv),
  \[[u_1+u_2,v]=\{[u_1+u_2,0]\cdot_c [0,v]\}\]
  so
  \[[u_1+u_2,0]^*\cdot_c [u_1+u_2,v]=[u_1+u_2,0]^*\cdot_c [u_1+u_2,0]\cdot_c [0,v].\]
  By Lemma \ref{lem:trp} parts (ii) and (iv)
  \[[u_1+u_2,0]^*\cdot_c [u_1+u_2,0]\cdot_c [0,v]=\{[0,w+v]|w\in \Sp(u_1+u_2)\}.\]
  Notice that if $v\in c(u_1,u_2)+\Sp(u_1,u_2)$ and $w\in \Sp(u_1+u_2)$,
  then $w+v\in c(u_1,u_2)+\Sp(u_1,u_2)$.  It follows that
  \[[u_1+u_2,0]^*\cdot_c [u_1,0]\cdot_c [u_2,0]=\{[0,c(u_1,u_2)+w]|w\in \Sp(u_1,u_2)\}.\]

  For the last statement, we have
  \[[u_1,0]\cdot_c[u_2,0]\subseteq [u_1+u_2,0]\cdot_c([u_1+u_2,0]^*\cdot_c
    [u_1,0]\cdot_c[u_2,0])\]
  which is contained in $[u_1+u_2,0]\T$ from the second statement.
    \end{proof}
  
\section{Realizability Conditions}\label{sec:rea}

In this section, we again let $V$ be a vector space over a field $F$, and
let $c$ be a cocycle, so from Theorem \ref{thm:mthg}, we get a metathin
hypergroup $\S$.  Let $S$ be an association scheme over a set $X$.  We will
say that $\S$ is {\it realizable as} $(S,X)$ if there is a bijection $\iota:\S\to S$
inducing an isomorphism from $\S$ to the hypergroup underlying $S$.  We say
that $\S$ is {\it realizable as an association scheme} if there is an
association scheme $S$ over a set $X$ such that $\S$ is realizable as $S$.
In this section, we give a necessary condition for the hypergroup
$\S$ to be realizable as an association scheme.

\begin{notn} If $\S$ is realizable as $(S,X)$ with bijection $\iota$, then
  for each $v\in V$, we write $v^{\sigma}$ for the element
  $[v,0]^{\iota}\in S$, and $v^{\tau}$ for the element
  $[0,v]^{\iota}\in S$.  Then the set of elements $v^{\tau}$ is the image
  of $\T$ under $\iota$; we will denote this set $T$.  Since $\iota$ induces an
  isomorphism of hypergroups, it follows from Lemmas \ref{lem:tra} and
  \ref{lem:tre} that $T$ is a strongly normal thin closed subset of $S$.
  Notice also that $0^{\sigma}=0^{\tau}=[0,0]^{\iota}=1_X$; see Lemma \ref{lem:neutral}.
\end{notn}

\begin{lem}\label{lem:vs} Let $v_1,v_2\in V$.  Then $v_1^\tau v_2^\tau=\{(v_1+v_2)^\tau\}$.
\end{lem}

\begin{proof}
  Since $\iota$ is a hypergroup isomorphism, we have
  \[v_1^\tau v_2^\tau=[0,v_1]^\iota [0,v_2]^\iota=([0,v_1]\cdot_c [0,v_2])^\iota\]
  By Lemma \ref{lem:trp}(iv),
  $[0,v_1]\cdot_c [0,v_2]=\{[0,v_1+v_2]\}$, so
  \[([0,v_1]\cdot_c [0,v_2])^\iota=\{[0,v_1+v_2]^\iota\}=\{(v_1+v_2)^\tau\}.\]
\end{proof}

\begin{lem}\label{lem:usu} Let $u,v\in V$.  Then
  \[(u^\sigma)^*v^\tau u^\sigma=\{(v+w)^\tau:w\in \Sp(u)\}\]
\end{lem}

\begin{proof}
  We have $(u^\sigma)^*v^\tau u^\sigma=([u,0]^\iota)^*[0,v]^\iota[u,0]^\iota$.  Since
  $\iota$ is an isomorphism of hypergroups, we get
  \[(u^\sigma)^*v^\tau u^\sigma=([u,0]^*\cdot_c [0,v]\cdot_c [u,0])^\iota.\]
  From Lemma \ref{lem:trp}(iv), $[u,0]^*\cdot_c [0,v]=[0,v]\cdot_c[u,0]^*$.
  From Lemma \ref{lem:trp}(ii), $[u,0]^*\cdot_c [u,0]=\{[0,w]|w\in \Sp(u)\}$.
  From Lemma \ref{lem:trp}(iv), $[0,v]\cdot_c [0,w]=\{[0,v+w]\}.$
  Therefore, $[u,0]^*\cdot_c [0,v]\cdot_c [u,0]=\{[0,v+w]|w\in \Sp(u)\}$
  so \[(u^\sigma)^*v^\tau u^\sigma =\{(v+w)^\tau|w\in \Sp(u)\}.\]
\end{proof}

\begin{lem}\label{lem:square} Let $u,v\in V$.  Suppose $x_0, x_1, x_2, x_3\in X$,
  with $x_1\in x_0v^\tau$, $x_2\in x_0 u^\sigma$, and $x_3\in x_1 u^\sigma$.
  Then $x_3\in x_2 (v+w)^\tau$ for some $w\in \Sp(u)$.
\end{lem}

\begin{proof} Since $x_2\in x_0u^\sigma$, we have $x_0\in x_2(u^\sigma)^*$.
  We then have \[x_3\in x_1u^\sigma\subseteq x_0v^\tau u^\sigma\subseteq x_2(u^\sigma)^* v^\tau u^\sigma.\]
  From Lemma \ref{lem:usu}, $x_3\in x_2(v+w)^\tau$ for some $w\in \Sp(u)$.
\end{proof}

\begin{lem}\label{lem:rook} Let $u_2,u_3\in V$.  Let $x_0,x_1,x_2,x_3\in X$.
  Suppose $x_1\in x_0 u_2^\sigma$, $x_2\in x_1 u_3^\sigma$, and $x_3\in x_0(u_2+u_3)^\sigma$.
  Then $x_2\in x_3 v^\tau$ for some $v\in c(u_2,u_3)+\Sp(u_2,u_3)$.
\end{lem}

\begin{proof}
  Since $x_3\in x_0(u_2+u_3)^\sigma$, we have $x_0\in x_3((u_2+u_3)^\sigma)^*$, so
  \begin{align*}x_2&\in x_1u_3^\sigma\\
                 &\subseteq x_0 u_2^\sigma u_3^\sigma\\
    &\subseteq x_3((u_2+u_3)^\sigma)^*(u_2^\sigma)(u_3)^\sigma\\
    &=x_3\left(([u_2+u_3,0]^\iota)^*[u_2,0]^\iota[u_3,0]^\iota\right).
  \end{align*}
  Since $\iota$ is an isomorphism of hypergroups,
  \[x_2\in x_3\left([u_2+u_3,0]^*\cdot_c [u_2,0]\cdot_c[u_3,0]\right)^\iota.\]
  By Lemma \ref{lem:realizablep}(ii),
  $x_2\in x_3v^\tau$, where $v\in c(u_2+u_3)+\Sp(u_2,u_3)$.
\end{proof}

\begin{defn}
  Suppose $\S$ is realizable as $(S,X)$ with bijection $\iota$.  A {\it
    transversal} for $S$ is a set of points $\{x_u\}_{u\in V}$ in $X$ such
  that $x_v\in x_0v^{\sigma}$ for each $v\in V$.
\end{defn}

To obtain a transversal, we can fix a point $x_0\in X$, and for each
$v\in V$, choose $x_v\in x_0v^{\sigma}$.  Notice that when $v=0$,
$x_0v^{\sigma}=\{x_0\}$, so that $x_v\in x_0v^{\sigma}$; thus the notation
for $x_0$ is not ambiguous.

\begin{lem}\label{lem:realizable1}
  Suppose $\S$ is realizable as $S$ with bijection $\iota$, and let
  $\{x_u\}_{u\in V}$ be a transversal.

  Then for each $u_1,u_2\in V$, there exists
  $v\in c(u_1,u_2)+\Sp(u_1)$ such that
  \[x_{u_1+u_2}v^\tau \subseteq x_{u_1}u_2^{\sigma}.\]
\end{lem}

\begin{proof}
  Let $u_1,u_2\in V$, and let $s\in S$ be the relation such that
  $x_{u_1+u_2}\in x_{u_1}s$.  Since $x_{u_1}\in x_0u_1^{\sigma}$, we have
  $x_0\in x_{u_1}(u_1^{\sigma})^*$.  Since
  $x_{u_1+u_2}\in x_0(u_1+u_2)^{\sigma}$, we then have
  \[x_{u_1+u_2}\in x_0(u_1+u_2)^{\sigma}\subseteq x_{u_1}(u_1^{\sigma})^*(u_1+u_2)^{\sigma}.\]

  Now, since $\iota$ is an isomorphism, and using Definition \ref{def:inverse}, we have
  \begin{align*}
    s\in (u_1^{\sigma})^*(u_1+u_2)^{\sigma}&=([u_1,0]^\iota)^*[u_1+u_2,0]^\iota\\
    &=([u_1,0]^*)^\iota [u_1+u_2,0]^\iota\\
                                     &=([u_1,0]^*\cdot_c[u_1+u_2,0])^\iota.
  \end{align*}
  Thus, by Lemma \ref{lem:realizablep}, $s=[u_2,w]^\iota$ for some $w\in -c(u_1,u_2)+\Sp(u_1)$.
  Let $v=-w$, so $v\in c(u_1,u_2)+\Sp(u_1)$.

  From Lemma \ref{lem:trp} (i and iv), $[u_2,-v]\in [u_2,0]\cdot_c[0,-v]=[u_2,0]\cdot_c[0,v]^*$.
  Therefore,
  \[s\in ([u_2,0]\cdot_c [0,v]^*)^\iota = ([u_2,0]^\iota)([0,v]^\iota)^*=u_2^{\sigma}(v^\tau)^*.\]
  So,
  \[x_{u_1+u_2}\in x_{u_1}s\subseteq x_{u_1}u_2^{\sigma}(v^\tau)^*.\]
  Since $v^{\tau}$ is thin,
  \[x_{u_1+u_2}v^\tau\subseteq x_{u_1}u_2^{\sigma}(v^\tau)^*v^{\tau}=x_{u_1}u_2^{\sigma}.\]
  
\end{proof}

  \begin{thm}\label{thm:realizable} Suppose $\S$ is realizable as $(S,X)$ with bijection $\iota$.  Then there exists a function $c':V\times V\to V$ such that
  \begin{itemize}
  \item for each $u_1,u_2\in V$, $c'(u_1,u_2)\in c(u_1,u_2)+\Sp(u_1)$;
  \item for each $u_1,u_2,u_3\in V$,
    \[c'(u_2,u_3)-c'(u_1+u_2,u_3)+c'(u_1,u_2+u_3)-c'(u_1,u_2)\in \Sp(u_2,u_3).\]
    \end{itemize}
\end{thm}

\begin{proof}
  We choose a transversal $\{x_u\}_{u\in V}$ for $S$.
  
  By Lemma \ref{lem:realizable1}, we may choose
  $c'(u_1,u_2)\in c(u_1,u_2)+\Sp(u_1)$ for each pair $u_1,u_2\in V$ such
  that \[x_{u_1+u_2}c'(u_1,u_2)^\tau\subseteq x_{u_1}u_2^{\sigma}.\]

  Now let $u_1, u_2, u_3\in V$.  We must
  show
  \[c'(u_2,u_3)-c'(u_1+u_2,u_3)+c'(u_1,u_2+u_3)-c'(u_1,u_2)\in
    \Sp(u_2,u_3).\]

  Let $x_1=x_{u_1}$, $x_2=x_{u_1+u_2}$ and $x_3=x_{u_1+u_2+u_3}$.

  Let $y_2\in x_2c'(u_1,u_2)^\tau$, $y_3\in x_3c'(u_1+u_2,u_3)^\tau$, and
  $w_3\in x_3c'(u_1,u_2+u_3)^\tau$.  Then from our choices of
  $c'(u_1,u_2)$, $c'(u_1+u_2,u_3)$, and $c'(u_1,u_2+u_3)$, we have
  $y_2\in x_1u_2^\sigma$, $y_3\in x_2u_3^\sigma$, and $w_3\in x_1(u_2+u_3)^\sigma$.
  
  Now, choose $z_3\in y_2u_3^\sigma$.  Since $y_2\in x_1u_2^\sigma$,
  $z_3\in y_2u_3^\sigma$, and $w_3\in x_1(u_2+u_3)^\sigma$, we obtain from
  Lemma \ref{lem:rook} that $z_3\in w_3 v^\tau$ for some
  $v\in c(u_2,u_3)+\Sp(u_2,u_3)$.  Since
  $c'(u_2,u_3)\in c(u_2,u_3)+\Sp(u_2)$, we have
  $v\in c'(u_2,u_3)+\Sp(u_2,u_3)$.
  
  Now, we have $y_2\in x_2c'(u_1,u_2)^\tau$, $y_3\in x_2u_3^\sigma$, and
  $z_3\in y_2u_3^\sigma$.  From Lemma \ref{lem:square}, we may choose
  $w\in \Sp(u_3)$ such that $z_3\in y_3 (c'(u_1,u_2)+w)^\tau$.

  Now,
  \[z_3\in y_3 (c'(u_1,u_2)+w)^\tau\subseteq x_3
    c'(u_1+u_2,u_3)^\tau(c'(u_1,u_2)+w)^\tau.\]
  Also,
  \[z_3\in w_3 v^\tau\subseteq x_3 c'(u_1,u_2+u_3)^\tau v^\tau.\]
  By Lemma \ref{lem:vs},
  \[z_3\in x_3 \left(c'(u_1+u_2,u_3)+c'(u_1,u_2)+w\right)^\tau\]
  and
  \[z_3\in x_3 \left(c'(u_1,u_2+u_3)+v\right)^\tau\]
  Therefore,
  \[c'(u_1+u_2,u_3)+c'(u_1,u_2)+w=c'(u_1,u_2+u_3)+v\]
  Since $w\in \Sp(u_3)$ and $v\in c'(u_2,u_3)+\Sp(u_2,u_3)$, we have
  \[c'(u_1+u_2,u_3)+c'(u_1,u_2)-c'(u_1,u_2+u_3)-c'(u_2,u_3)\in \Sp(u_2,u_3),\]
  which implies the claim.
  
\end{proof}

\section{Example construction}\label{sec:exa}

In this section, we assume the field $F$ has characteristic not equal to
$2$, and the dimension of $V$ is $3$.  We let $e_1,e_2,e_3$ denote a basis
for $V$.  We will define a cocycle $c$, and hence a metathin hypergroup
$\S$, and we will show that there does not exist a function $c'$ satisfying
the conditions of Theorem \ref{thm:realizable}.

For three vectors $v_1, v_2, v_3\in V$, we let $[v_1,v_2,v_3]$ denote the
$3\times 3$ matrix whose row vectors are $v_1, v_2$ and $v_3$.

\begin{con}\label{con:coc} Given $v_1,v_2\in V$, if $\Sp(v_1,v_2)\neq \Sp(e_1,e_2)$, let
  $c(v_1,v_2)=0$.  Otherwise, let $c(v_1,v_2)=\det([v_1,v_2,e_3])e_3$.
\end{con}

\begin{rem}\label{rem:con} If $\Sp(v_1,v_2)$ is a proper subspace of
  $\Sp(e_1,e_2)$, then $\det([v_1,v_2,e_3])=0$, so we could have defined
  $c$ by letting $c(v_1,v_2)=\det([v_1,v_2,e_3])e_3$ whenever
  $v_1,v_2\in \Sp(e_1,e_2)$, and $c(v_1,v_2)=0$ otherwise.
\end{rem}

\begin{lem}\label{lem:cocycle} The function $c$ defined in Construction
  \ref{con:coc} is a cocycle.
\end{lem}

\begin{proof} First, if $v_1,v_2$ are both $0$, then
  $\Sp(v_1,v_2)\neq \Sp(e_1,e_2)$, so $c(0,0)=0$.

  Now, let $u,v,w\in V$.  We must show
  \[c(v,w)-c(u+v,w)+c(u,v+w)-c(u,v)\in \Sp(u,v,w).\]

  If $\Sp(u,v,w)=V$ the condition holds.  We will therefore assume
  $\Sp(u,v,w)$ is a proper subspace of $V$.

  Likewise, if each of the terms
  $c(v,w)$, $c(u+v,w)$, $c(u,v+w)$, and $c(u,v)$ are all equal to $0$, then
  the claim holds.  We may therefore assume that one of the following four
  terms is equal to $\Sp(e_1,e_2)$:
  \[\Sp(v,w), \Sp(u+v,w), \Sp(u,v+w), \Sp(u,v).\]

  Each of these subspaces are contained in $\Sp(u,v,w)$, so we must have
  $\Sp(e_1,e_2)\subseteq \Sp(u,v,w)$.  But since $\Sp(u,v,w)$ is a proper
  subspace of $V$, it can have dimension at most $2$.  Thus, we must have
  $\Sp(e_1,e_2)=\Sp(u,v,w)$.

  Thus, $u,v,w$ are all contained in $\Sp(e_1,e_2)$.
  Therefore, by Remark \ref{rem:con}, we have

  \begin{itemize}
  \item $c(v,w)=\det([v,w,e_3])e_3$;
  \item $c(u+v,w)=\det([u+v,w,e_3])e_3$;
  \item $c(u,v+w)=\det([u,v+w,e_3])e_3$;
  \item $c(u,v)=\det([u,v,e_3])e_3$
  \end{itemize}

  By the multilinearity of the determinant,
  \[(\det([v,w,e_3])-\det([u+v,w,e_3])+\det([u,v+w,e_3])-\det([u,v,e_3]))=0.\]
  It follows that
  \[c(v,w)-c(u+v,w)+c(u,v+w)-c(u,v)=0\in \Sp(u,v,w).\]
  \end{proof}
  
  By Theorem \ref{thm:mthg}, we obtain a hypergroup $\S$ from the cocycle
  $c$.  It remains to show that there does not exist a function $c'$
  satisfying the conditions of Theorem \ref{thm:realizable}.

  \begin{lem}\label{lem:1} Suppose $c':V\times V\to V$ satisfies the conditions of
    Theorem \ref{thm:realizable}.  Let $v_1,v_2,v_3\in V$ be a basis.  Then
    \begin{align*}
      (c'(v_1+v_2,v_3)&+c'(v_1,v_2)+c'(v_3,v_2))\\
                      &-(c'(v_1+v_3,v_2)+c'(v_1,v_3)+c'(v_2,v_3))\in \Sp(v_2,v_3).
      \end{align*}
  \end{lem}

  \begin{proof}
    Applying the condition to $v_1,v_2,v_3$ and then $v_1,v_3,v_2$, we obtain
    \[c'(v_2,v_3)-c'(v_1+v_2,v_3)+c'(v_1,v_2+v_3)-c'(v_1,v_2)\in \Sp(v_2,v_3)\]
    \[c'(v_3,v_2)-c'(v_1+v_3,v_2)+c'(v_1,v_3+v_2)-c'(v_1,v_3)\in \Sp(v_2,v_3).\]
    Subtracting the first expression from the second yields the claim.
  \end{proof}

  \begin{notn}\label{not:pi} Given a basis $\{x,y,z\}$ of $V$, we write $\pi_{x,y,z}$ for the
    linear transformation $V\to F$ taking $ax+by+cz$ to $a$, for $a,b,c\in F$.
  
  \end{notn}

  \begin{rem}\label{rem:1} Note that $\pi_{x,y,z}=\pi_{x,z,y}$.  Therefore, from
    Lemma \ref{lem:1}, we have
    \begin{align*}
    (c'(v_1+v_2,v_3)&+c'(v_1,v_2)+c'(v_3,v_2))^{\pi_{v_1,v_2,v_3}}\\
                    &=((c'(v_1+v_3,v_2)+c'(v_1,v_3)+c'(v_2,v_3))^{\pi_{v_1,v_3,v_2}}.
                      \end{align*}
  \end{rem}

  Now let $S_4$ denote the symmetric group on $4$ elements.  For each
  $\sigma\in S_4$, let $\sgn(\sigma)$ be $1$ if $\sigma$ is even and $-1$
  if $\sigma$ is odd.

  \begin{lem}\label{lem:2} Suppose $c':V\times V\to V$ satisfies the conditions of
    Theorem \ref{thm:realizable}.  Let $v_1,v_2,v_3,v_4$ be four elements
    in $V$ such that each subset of three is a basis of $V$.  Then
    \[\sum_{\sigma\in S_4}\text{sgn}(\sigma)\left(c'(v_{1^\sigma}+v_{2^\sigma},v_{3^\sigma})+c'(v_{1^\sigma},v_{2^\sigma})+c'(v_{3^\sigma},v_{2^\sigma})\right)^{\pi_{v_{1^\sigma},v_{2^\sigma},v_{3^\sigma}}}=0.\]
  \end{lem}

  \begin{proof} Let $\tau$ be the transposition $(2,3)$.  Replacing each
    $\sigma$ in the given sum with $\tau\sigma$ simply reorders the sum.
    Notice also that for each $\sigma\in S_4$, $2^{\tau\sigma}=3^\sigma$
    and $3^{\tau\sigma}=2^\sigma$, and
    $\sgn(\tau\sigma)=-\sgn(\sigma)$.  So, we have
    \begin{align*}
      \sum_{\sigma\in S_4}&\text{sgn}(\sigma)\left(c'(v_{1^\sigma}+v_{2^\sigma},v_{3^\sigma})+c'(v_{1^\sigma},v_{2^\sigma})+c'(v_{3^\sigma},v_{2^\sigma})\right)^{\pi_{v_{1^\sigma},v_{2^\sigma},v_{3^\sigma}}}\\
      &=-\sum_{\sigma\in S_4}\text{sgn}(\sigma)\left(c'(v_{1^\sigma}+v_{3^\sigma},v_{2^\sigma})+c'(v_{1^\sigma},v_{3^\sigma})+c'(v_{2^\sigma},v_{3^\sigma})\right)^{\pi_{v_{1^\sigma},v_{3^\sigma},v_{2^\sigma}}}
    \end{align*}
    Since each subset of three of the elements in $v_1,v_2,v_3,v_4$ forms a basis,
    we may apply 
    Remark \ref{rem:1} to the basis $v_{1^\sigma}, v_{2^\sigma}, v_{3^\sigma}$ for any $\sigma\in S_4$ to get
    \begin{align*}
      &\left(
    c'(v_{1^\sigma}+v_{2^\sigma},v_{3^\sigma})+
    c'(v_{1^\sigma},v_{2^\sigma})+
    c'(v_{3^\sigma},v_{2^\sigma})
        \right)^{\pi_{v_{1^\sigma},v_{2^\sigma},v_{3^\sigma}}}\\
      &=\left(c'(v_{1^\sigma}+v_{3^\sigma},v_{2^\sigma})+c'(v_{1^\sigma},v_{3^\sigma})+c'(v_{2^\sigma},v_{3^\sigma})\right)^{\pi_{v_{1^\sigma},v_{3^\sigma},v_{2^\sigma}}}
 \end{align*}
 so that
    \begin{align*}
      \sum_{\sigma\in S_4}&\text{sgn}(\sigma)\left(c'(v_{1^\sigma}+v_{2^\sigma},v_{3^\sigma})+c'(v_{1^\sigma},v_{2^\sigma})+c'(v_{3^\sigma},v_{2^\sigma})\right)^{\pi_{v_{1^\sigma},v_{2^\sigma},v_{3^\sigma}}}\\
      &=\sum_{\sigma\in S_4}\text{sgn}(\sigma)\left(c'(v_{1^\sigma}+v_{3^\sigma},v_{2^\sigma})+c'(v_{1^\sigma},v_{3^\sigma})+c'(v_{2^\sigma},v_{3^\sigma})\right)^{\pi_{v_{1^\sigma},v_{3^\sigma},v_{2^\sigma}}}.
    \end{align*}

    Since we are assuming the characteristic of $F$ is not equal to $2$,
    the claim follows.    
  \end{proof}

  \begin{lem}\label{lem:3a} Let $\{v_1,v_2,v_3\}$ be a basis for $V$.
    
    Then for any $u\in \Sp(v_1+v_2,v_3)$, we have $u^{\pi_{v_1,v_2,v_3}}=u^{\pi_{v_2,v_1,v_3}}$.
  \end{lem}

  \begin{proof}
    Since $u\in \Sp(v_1+v_2,v_3)$, there exists $a,b\in F$ such that
    \[u=a(v_1+v_2)+bv_3=av_1+av_2+bv_3.\]
    Then $u^{\pi_{v_1,v_2,v_3}}=a=u^{\pi_{v_2,v_1,v_3}}$.
  \end{proof}

  \begin{lem}\label{lem:3b} Let $v_1,v_2,v_3,v_4\in V$ be four elements such that $\{v_1,v_2,v_3\}$ and $\{v_1,v_2,v_4\}$ each form a basis of $V$.  Let $d\in \Sp(v_1,v_2)$.  Then $d^{\pi_{v_1,v_2,v_3}}=d^{\pi_{v_1,v_2,v_4}}$.
  \end{lem}

  \begin{proof} Since $d\in \Sp(v_1,v_2)$, there exists $a,b\in F$ such that $d=av_1+bv_2$.  Then $d=av_1+bv_2+0v_3$ and $d=av_1+bv_2+0v_4$.  Therefore,
    \[d^{\pi_{v_1,v_2,v_3}}=a=d^{\pi_{v_1,v_2,v_4}}.\]
  \end{proof}
  
\begin{lem}\label{lem:3} Let $d:V\times V\to V$ be a function such that for
  each $u,v\in V$, $d(u,v)\in \Sp(u,v)$.  Let $v_1,v_2,v_3,v_4$
  be four elements in $V$ such that any subset of three forms a basis.  Then the following equations hold:

  \begin{enumerate}[label=(\roman*)]
    \item 
  \[\sum_{\sigma\in S_4}\text{sgn}(\sigma)\left(d(v_{1^\sigma}+v_{2^\sigma},v_{3^\sigma})\right)^{\pi_{v_{1^\sigma},v_{2^\sigma},v_{3^\sigma}}}=0.\]
\item
   \[\sum_{\sigma\in S_4}\text{sgn}(\sigma)\left(d(v_{1^\sigma},v_{2^\sigma})\right)^{\pi_{v_{1^\sigma},v_{2^\sigma},v_{3^\sigma}}}=0.\]

 \item
    \[\sum_{\sigma\in S_4}\text{sgn}(\sigma)\left(d(v_{3^\sigma},v_{2^\sigma})\right)^{\pi_{v_{1^\sigma},v_{2^\sigma},v_{3^\sigma}}}=0.\]

    \end{enumerate}
\end{lem}

\begin{proof}
  \begin{enumerate}
  \item Let $\tau$ be the transposition $(1,2)$.  Then replacing each
    $\sigma$ by $\tau\sigma$, we get
  \begin{align*}
    \sum_{\sigma\in S_4}&\sgn(\sigma)(d(v_{1^\sigma}+v_{2^\sigma},v_{3^\sigma}))^{\pi_{v_{1^\sigma},v_{2^\sigma},v_{3^\sigma}}}\\
                        &=\sum_{\sigma\in S_4}\sgn(\tau\sigma)(d(v_{2^\sigma}+v_{1^\sigma},v_{3^\sigma}))^{\pi_{v_{2^\sigma},v_{1^\sigma},v_{3^\sigma}}}\\
                        &=-\sum_{\sigma\in S_4}\sgn(\sigma)(d(v_{2^\sigma}+v_{1^\sigma},v_{3^\sigma}))^{\pi_{v_{2^\sigma},v_{1^\sigma},v_{3^\sigma}}}\\
  \end{align*}
  
  On the other hand, for each $\sigma$, applying Lemma \ref{lem:3a} to
  $d(v_{1^{\sigma}}+ v_{2^{\sigma}},v_{3^{\sigma}})$ yields
    \begin{align*}
      \sum_{\sigma\in S_4}&\sgn(\sigma)(d(v_{1^\sigma}+v_{2^\sigma},v_{3^\sigma}))^{\pi_{v_{1^\sigma},v_{2^\sigma},v_{3^\sigma}}}\\
                          &=\sum_{\sigma\in S_4}\sgn(\sigma)(d(v_{2^\sigma}+v_{1^\sigma},v_3^{\sigma}))^{\pi_{v_{2^\sigma},v_{1^\sigma},v_{3^\sigma}}}
    \end{align*}
    Since the characteristic of $F$ is not $2$, the first claim follows.

  \item
    Let $\tau$ be the transposition $(3,4)$.  Then replacing each
    $\sigma$ by $\tau\sigma$, we get
    \[\sum_{\sigma\in S_4} \sgn(\sigma)\left(d(v_{1^{\sigma}},v_{2^\sigma})\right)^{\pi_{v_{1^\sigma},v_{2^\sigma},v_{3^\sigma}}}=
      -\sum_{\sigma\in S_4}
      \sgn(\sigma)(d\left(v_{1^{\sigma}},v_{2^\sigma})\right)^{\pi_{v_{1^\sigma},v_{2^\sigma},v_{4^\sigma}}}.\]
    On the other hand, for each $\sigma$, our hypothesis gives
    \[d(v_{1^{\sigma}},v_{2^{\sigma}})\in \Sp(v_{1^\sigma},v_{2^\sigma}),\]
    so applying Lemma \ref{lem:3b} to $v_{1^{\sigma}}, v_{2^{\sigma}}, v_{3^{\sigma}}, v_{4^{\sigma}}$ gives \[d(v_{1^{\sigma}},v_{2^{\sigma}})^{\pi_{v_{1^\sigma},v_{2^\sigma},v_{3^\sigma}}}=d(v_{1^\sigma},v_{2^\sigma})^{\pi_{v_{1^\sigma}},v_{2^\sigma},v_{4^\sigma}}.\]  Therefore,
    \[\sum_{\sigma\in S_4} \sgn(\sigma)\left(d(v_{1^{\sigma}},v_{2^\sigma})\right)^{\pi_{v_{1^\sigma},v_{2^\sigma},v_{3^\sigma}}}=\sum_{\sigma\in S_4} \sgn(\sigma)\left(d(v_{1^{\sigma}},v_{2^\sigma})\right)^{\pi_{v_{1^\sigma},v_{2^\sigma},v_{4^\sigma}}}.\]
    The second claim now follows since the characteristic of $F$ is not $2$.

    \item For each $\sigma\in S_4$, $d(v_{3^\sigma},v_{2^\sigma})$ belongs to $\Sp(v_{3^\sigma},v_{2^\sigma})=\Sp(v_{2^\sigma},v_{3^\sigma})$.  Since $v_{1^{\sigma}}, v_{2^{\sigma}}, v_{3^{\sigma}}$ forms a basis, we must have $d(v_{3^\sigma},v_{2^\sigma})^{\pi_{v_{1^\sigma},v_{2^\sigma},v_3^{\sigma}}}=0$.  The third claim follows by summing over all $\sigma\in S_4$.
    
\end{enumerate}

\end{proof}

\begin{lem}\label{lem:4} Let $c:V\times V\to V$ be a cocycle, and suppose
$c':V\times V\to V$ satisfies the conditions of
    Theorem \ref{thm:realizable}.  Let $v_1,v_2,v_3,v_4$ be four elements
    in $V$ such that each subset of three is a basis of $V$.  Then
    \[\sum_{\sigma\in S_4}\sgn(\sigma)\left(c(v_{1^\sigma}+v_{2^\sigma},v_{3^\sigma})+c(v_{1^\sigma},v_{2^\sigma})+c(v_{3^\sigma},v_{2^\sigma})\right)^{\pi_{v_{1^\sigma},v_{2^\sigma},v_{3^\sigma}}}=0.\]
  \end{lem}

  \begin{proof}
    Recall that for each $u,v\in V$, $c'(u,v)\in c(u,v)+\Sp(u)$.  Letting
    $d(u,v)=c(u,v)-c'(u,v)$, we get $d(u,v)\in \Sp(u)\subseteq \Sp(u,v)$
    and $c(u,v)=c'(u,v)+d(u,v)$.
    
    By Lemma \ref{lem:2}, we have
    \[\sum_{\sigma\in S_4}\text{sgn}(\sigma)\left(c'(v_{1^\sigma}+v_{2^\sigma},v_{3^\sigma})+c'(v_{1^\sigma},v_{2^\sigma})+c'(v_{3^\sigma},v_{2^\sigma})\right)^{\pi_{v_{1^\sigma},v_{2^\sigma},v_{3^\sigma}}}=0.\]

    By Lemma \ref{lem:3}, we have
    \[\sum_{\sigma\in S_4}\text{sgn}(\sigma)\left(d(v_{1^\sigma}+v_{2^\sigma},v_{3^\sigma})+d(v_{1^\sigma},v_{2^\sigma})+d(v_{3^\sigma},v_{2^\sigma})\right)^{\pi_{v_{1^\sigma},v_{2^\sigma},v_{3^\sigma}}}=0.\]
    Adding the two equations above yields the claim.
  \end{proof}

  \begin{lem}\label{lem:5}
    Let $v_1=e_1, v_2=e_2, v_3=e_3, v_4=e_1+e_2+e_3$.  Then any three of the four elements $v_1,v_2,v_3,v_4$ forms a basis, and
  \[\sum_{\sigma\in S_4}\sgn(\sigma)\left(c(v_{1^\sigma}+v_{2^\sigma},v_{3^\sigma})+c(v_{1^\sigma},v_{2^\sigma})+c(v_{3^\sigma},v_{2^\sigma})\right)^{\pi_{v_{1^\sigma},v_{2^\sigma},v_{3^\sigma}}}=2.\]  
\end{lem}

\begin{proof}
  The fact that any three of the four elements $v_1,v_2,v_3,v_4$ forms a basis is easy to check.  We will now use the definition of $c$ to compute the needed sum.
  In order for $c(v_{1^\sigma}+v_{2^{\sigma}},v_{3^\sigma})$ to be nonzero, we must have $v_{1^{\sigma}}+v_{2^{\sigma}}$ and $v_{3^\sigma}$ both in $\Sp(e_1,e_2)$.  In particular, $3^{\sigma}$ must be $1$ or $2$, so $\{1^\sigma, 2^{\sigma}\}$ cannot be $\{1,2\}$.  Thus, $\{1^\sigma,2^\sigma\}$ must be one of the following sets \[\{1,3\}, \{1,4\}, \{2,3\}, \{2,4\}, \{3,4\}.\]  Then $v_{1^\sigma}+v_{2^\sigma}$ must be one of the following vectors:
    \[e_1+e_3,2e_1+e_2+e_3,e_2+e_3, e_1+2e_2+e_3, e_1+e_2+2e_3.\]
    Since the characteristic of $F$ is not $2$, $v_{1^{\sigma}}+v_{2^{\sigma}}$ is not contained in $\Sp(e_1,e_2)$ in any of these cases.  Therefore, $c(v_{1^\sigma}+v_{2^\sigma},v_{3^\sigma})=0$ for each $\sigma\in S_4$.

    Now, in order for $c(v_{1^\sigma},v_{2^\sigma})$ to be nonzero, we must
    have $\{1^\sigma,2^\sigma\}=\{1,2\}$.  There are four permutations
    $\sigma$ with this property: $\text{id}, (1,2)(3,4), (3,4)$, and
    $(1,2)$.  Similarly, in order for $c(v_{3^\sigma},v_{2^\sigma})$ to be
    nonzero, we must have $\{2^\sigma,3^\sigma\}=\{1,2\}$.  Again, we have
    four possibilities for $\sigma$: $(1,3,2), (3,1,4), (3,1)$ and
    $(1,4,3,2)$.  In all, we have eight terms to consider:
    \begin{align*}
      \sum_{\sigma\in S_4}\text{sgn}(\sigma)
      &\left(c(v_{1^\sigma}+v_{2^\sigma},v_{3^{\sigma}})+c(v_{1^{\sigma}},v_{2^\sigma})+c(v_{3^\sigma},v_{2^\sigma})\right)^{\pi_{v_{1^\sigma},v_{2^{\sigma}},v_{3^{\sigma}}}}\\
      =&c(v_1,v_2)^{\pi_{v_1,v_2,v_3}}+c(v_2,v_1)^{\pi_{v_2,v_1,v_4}}\\
      &-c(v_1,v_2)^{\pi_{v_1,v_2,v_4}}-c(v_2,v_1)^{\pi_{v_2,v_1,v_3}}\\
      &+c(v_2,v_1)^{\pi_{v_3,v_1,v_2}}+c(v_1,v_2)^{\pi_{v_4,v_2,v_1}}\\
      &-c(v_1,v_2)^{\pi_{v_3,v_2,v_1}}-c(v_2,v_1)^{\pi_{v_4,v_1,v_2}}.
    \end{align*}

    Since $v_1=e_1$ and $v_2=e_2$, we have $c(v_1,v_2)=\det([e_1,e_2,e_3])e_3=e_3$
    and $c(v_2,v_1)=\det([e_2,e_1,e_3])e_3=-e_3$.  With these substitutions, we obtain
    \begin{align*}
      \sum_{\sigma\in S_4}\text{sgn}(\sigma)
      &\left(c(v_{1^\sigma}+v_{2^\sigma},v_{3^{\sigma}})+c(v_{1^{\sigma}},v_{2^\sigma})+c(v_{3^\sigma},v_{2^\sigma})\right)^{\pi_{v_{1^\sigma},v_{2^{\sigma}},v_{3^{\sigma}}}}\\
      =&(e_3)^{\pi_{v_1,v_2,v_3}}+(-e_3)^{\pi_{v_2,v_1,v_4}}\\
      &-(e_3)^{\pi_{v_1,v_2,v_4}}-(-e_3)^{\pi_{v_2,v_1,v_3}}\\
      &+(-e_3)^{\pi_{v_3,v_1,v_2}}+(e_3)^{\pi_{v_4,v_2,v_1}}\\
      &-(e_3)^{\pi_{v_3,v_2,v_1}}-(-e_3)^{\pi_{v_4,v_1,v_2}}.
    \end{align*}
    Finally, recall that $v_4=e_1+e_2+e_3=v_1+v_2+v_3$, so $e_3=v_3=v_4-v_1-v_2$.
    Therefore,
    \begin{align*}
      \sum_{\sigma\in S_4}\text{sgn}(\sigma)
      &\left(c(v_{1^\sigma}+v_{2^\sigma},v_{3^{\sigma}})+c(v_{1^{\sigma}},v_{2^\sigma})+c(v_{3^\sigma},v_{2^\sigma})\right)^{\pi_{v_{1^\sigma},v_{2^{\sigma}},v_{3^{\sigma}}}}\\
      =&(0v_1+0v_2+1v_3)^{\pi_{v_1,v_2,v_3}}+(1v_2+1v_1-1v_4)^{\pi_{v_2,v_1,v_4}}\\
      &-(-1v_1-1v_2+1v_4)^{\pi_{v_1,v_2,v_4}}-(0v_2+0v_1+-1v_3)^{\pi_{v_2,v_1,v_3}}\\
      &+(-1v_3+0v_1+0v_2)^{\pi_{v_3,v_1,v_2}}+(1v_4+-1v_2+-1v_1)^{\pi_{v_4,v_2,v_1}}\\
      &-(1v_3+0v_2+0v_1)^{\pi_{v_3,v_2,v_1}}-(-1v_4+1v_1+1v_2)^{\pi_{v_4,v_1,v_2}}\\
      &=0+1+1+0+-1+1+-1+1\\
      &=2.
    \end{align*}
    
     \end{proof}

     \begin{thm}\label{thm:nonrealizable} The metathin hypergroup $\S$ associated to the cocycle $c$ of Construction \ref{con:coc} cannot be realized as an assocation scheme.
     \end{thm}

     \begin{proof}
       If $\S$ could be realized, then by Theorem \ref{thm:realizable}, we
       would be able to find a function $c':V\times V\to V$ satisfying the
       two conditions of that theorem.  Then combining Lemma \ref{lem:4}
       with \ref{lem:5}, we obtain $2=0$, contradicting the assumption
       that $F$ has characteristic not equal to $2$.
     \end{proof}

\bibliographystyle{plain} 

\end{document}